\documentclass[11pt,letterpaper]{amsart}
\usepackage[utf8]{inputenc}

\usepackage{amsmath,blkarray,booktabs, bigstrut}
\usepackage{times,amsfonts,mathabx,amssymb,amsrefs,mathrsfs,tikz}
\usetikzlibrary{decorations,decorations.pathmorphing}
\usepackage{todonotes}

\usepackage{amssymb,datetime,enumerate,graphicx,mathabx,ragged2e,relsize,setspace,tikz-cd,upgreek}
\usepackage{tikz-cd}

\newcommand{\Z}{{\mathbb Z}}

\newcommand{\fol}{{\rm Fol}}

\newtheorem{thm}{Theorem}[section]
\newtheorem{prop}[thm]{Proposition}
\newtheorem{claim}[thm]{Claim}
\newtheorem{cor}[thm]{Corollary}
\newtheorem{lem}[thm]{Lemma}
\theoremstyle{definition}
\newtheorem{defn}[thm]{Definition}

\newtheorem{rem}[thm]{Remark}

\newtheorem*{thm*}{Theorem}
\newtheorem*{cor*}{Corollary}
\newcommand{\thistheoremname}{}

\newtheorem*{genericthm*}{\thistheoremname}
\newenvironment{namedthm*}[1]
  {\renewcommand{\thistheoremname}{#1}%
   \begin{genericthm*}}
  {\end{genericthm*}}
\newtheorem*{genericcor*}{\thistheoremname}
\newenvironment{namedcor*}[1]
  {\renewcommand{\thistheoremname}{#1}%
   \begin{genericthm*}}
  {\end{genericthm*}}

\address{A.E.: C.N.R.S., Sorbonne University, 4 place de  Jussieu,  
75252, Paris Cedex 5,  France}
\email{anna.erschler@sorbonne-universite.fr  }

\address{T.Z.:  Department of  Mathematics,  UC San Diego,  9500 Gilman Dr, La Jolla, CA 92093} 
\email{tzheng2@math.ucsd.edu}

\begin{document}

\title{Lacunary small
groups and their subgroups}

\author{Anna Erschler}
\author{Tianyi Zheng}

\begin{abstract}
We construct lacunary diffusive groups such that each finitely generated subgroup of these groups is either finite, or virtually cyclic, or not quasi-isometric to any group satisfying an identity. 
In particular, these groups do not have infinite finitely generated subgroups that are quasi-isometric to a solvable group of exponential growth.
\end{abstract}

\maketitle

\section{Introduction and statement of the results}


Let $G$ be an infinite group equipped with a finite generating set
$S$, denote by $d_S$ the word distance with respect to $S$.
Let $\mu$ be the uniform measure on $S\cup S^{-1}$, we refer
to random walk $(W_{n})_{n=0}^{\infty}$ with step distribution $\mu$
as a simple random walk on $G$. There are several asymptotic properties
that express the fact that an infinite finitely generated group is
``small''. One of them is diffusiveness, the property that the expected
length $L(n)=\mathbb{E}\left[d_S(e,W_{n})\right]$ of the random walk at
time $n$ satisfies $L(n)\simeq\sqrt{n}$. The function $L(n)$ is
called the \textit{drift function} of a random walk (also called the
rate of escape); it is known that for a simple random walk on any finitely generated
infinite group, we have that there exists a constant $C>0$ such that $L(n)\ge C\sqrt{n}$,
see \cite{jamesperes}. Therefore, diffusive
random walks have asymptotically the smallest possible drift functions.
Another smallness property is that the F{\o}lner function of $G$
is asymptotically equivalent to the volume growth function $v_{G,S}(n)$,
which counts the number of elements of $G$ of word length at most
$n$.
The F{\o}lner function is defined as $\fol_{G,S}(n)=\min\#V$, 
where the minimum is taken over finite subsets such that 
\[
\#\partial_{S}V/\#V\le1/n,
\]
where $\partial_SV=\{v\in V:\ d_S(v,V^c)=1\}$ denotes the vertex boundary of the set $V$. 
This notion is introduced by Vershik in \cite{vershik},
where he pointed out that this function seems to be strictly greater than the growth function for some examples of groups (a wreath product  $\mathbb{Z}\wr \mathbb{Z}$). In \cite{kaimanovichvershik}
a question of realization of groups with prescribed F{\o}lner functions is asked 
(see 2. of Subsection 5.4). For over-exponential functions under a minor regularity assumption, this question is answered by a joint work of Brieussel and the second named author \cite{brieusselzheng}. 
By the Coulhon-Saloff-Coste inequality, we know that the F{\o}lner
function is at least $cv_{G,S}(cn)$ for some constant $c>0$, so that
groups with $\fol_{G,S}(n)\simeq v_{G,S}(n)$ are groups with asymptotically
the smallest possible F{\o}lner functions among groups of a given
growth function. One may also consider smallness properties expressed
in terms of slow decay of the return probabilities. 
These and other smallness conditions will be reviewed in Section \ref{sec:prem}.

Polynomial growth groups satisfy these smallness conditions: such
properties can be deduced from the fact that they are virtually nilpotent,
as it follows from the Gromov polynomial growth theorem \cite{gromovpolynomial}.
These smallness properties can also be obtained directly using
the polynomial growth assumption \cite{hebischsaloffcoste}. 
The polynomial growth theorem holds if the assumption is verified
on a subsequence of $n$, \cite{vandendrieswilkie}. Thus, there is
no motivation to consider the notion of ``lacunary polynomial growth'':
to say that a group is of ``lacunary polynomial growth'' is the
same as to say that it is of polynomial growth. 
There are also many examples of groups of exponential growth verifying
smallness conditions, such as polycyclic groups \cite{pittet}, more
generally solvable groups of finite Pr{\"u}fer rank \cite{cornuliertessera};
or groups of finite Assouad-Nagata dimension (\cites{nowak, erschlermitrofanov}).
It is a challenge to characterize algebraically groups with smallness
conditions.

We say that a group $G$ is \textit{lacunary diffusive}, 
if a simple random walk on $G$ is
diffusive on some time scales: there exists a subsequence of times
$t_{i}\to\infty$ and a constant $C>0$ such that the drift function
of this random walk satisfies $L(t_{i})\le C\sqrt{t_{i}}$ for all
$i$. Analogously, we consider other lacunary smallness conditions.




The class of lacunary diffusive groups is more abundant than diffusive
groups. In particular, it contains many examples of solvable groups: we have already mentioned some examples of solvable groups that are diffusive. 
The existence of
{\it controlled F{\o}lner couples} in solvable groups of finite Pr{\"u}fer rank is shown in the afore-mentioned work by Cornulier and Tessera \cite{cornuliertessera}; and by \cite[Thm 1.6]{pereszheng}
the latter condition implies diffusivity.
There are examples of solvable groups that are lacunary diffusive without being diffusive,
in particular, nilpotent-by-cyclic groups, see \cite[Theorem 1.5]{erschlerzheng}.

In this paper, we construct examples
of lacunary diffusive (and lacunary small) groups that are far from
being solvable. We prove that

\begin{thm} \label{thm:subgroupsid} There exist lacunary diffusive
finitely generated groups, with the property that for such a group
$G$, any finitely generated infinite subgroup of $G$ is either virtually
cyclic or is not quasi-isometric to any group satisfying an identity.
Moreover, there is a continuum of non-quasi-isometrically equivalent
elementary amenable groups with the above property. \end{thm}

Being solvable of step $s$ is an example of an identity of groups.
Thus, the statement of the theorem implies in particular that there
exist lacunary diffusive groups that are not solvable; and moreover,
do not contain quasi-isometrically embedded solvable groups of exponential
growth. This answers a question of Assaf Naor (private communication),  motivated
by embedding problems of groups with locally diffusive simple random walks.

The groups in the proof of Theorem \ref{thm:subgroupsid} are cyclic
extensions of locally finite, locally nilpotent groups. We continue
the study of these groups that we considered in \cite{erschlerzheng};
here we explain in more detail their lacunary smallness properties.
The goal of this paper is to control the subgroups and quasi-isometric
embeddings of solvable groups in these groups.


Since the growth of a finitely generated solvable group is either
polynomial or exponential (by a result of Milnor \cite{milnor68}
and Wolf \cite{wolf68}), we have that a group of intermediate growth has
the property that any subgroup in it is either of polynomial growth
or non-quasi-isometric to a solvable group. 
We mention that it is also an open problem whether a group of intermediate
growth can satisfy an identity, see \cite{cornuliermann}.
It is also an open problem whether there exists a group of intermediate growth on which simple random walk is (lacunary) diffusive. 


Finally, we remark that it seems interesting to ask whether the claim
of Theorem \ref{thm:subgroupsid} can be strengthened: namely, if the statement
holds with the condition of ``lacunary diffusive'' replaced
by ``diffusive''. The groups constructed in the proof of the
theorem are lacunary hyperbolic. We believe that diffusive  not virtually cyclic groups cannot be lacunary hyperbolic. 

\textbf{Acknowledgments.} The first named author was supported by
ANR PLAGE and the Marvin V. and Beverly J. Mielke Fund. The second
named author is partially supported by NSF grant DMS-2348143. 
The authors are grateful for the helpful comments of the referee.
\section{Preliminaries}

\label{sec:prem}

\subsection{Asymptotic invariants of amenable groups}


We consider a finitely generated group $G$ equipped with a finite
generating set $S$. For $g\in G$, the word length $l_{S}(g)$ is
defined as the smallest $l$ such that $g$ is equal to a product
of $l$ elements of $S\cup S^{-1}$. For $x,y\in G$, the word metric
$d_{S}$ is given by $d_{S}(x,y)=l_{S}(x^{-1}y)$. Consider a subset
$V\subset G$. The vertex boundary of $V$, denoted as $\partial_{S}V$,
is the set of elements of $V$ at the word distance one from the complement
of $V$:
\[
\partial_{S}V=\{v\in V:\exists s\in S\cup S^{-1},vs\notin V\}.
\]
This notion is of particular interest for finite sets $V$. It leads
to one of the equivalent definitions of \textit{amenability}: a finitely
generated group is amenable if and only if for any $\varepsilon>0$
there exists a finite set $V$ with $\#\partial_{S}V/\#V\le\varepsilon$.
This characterization of amenability is called the \textit{F{\o}lner
criterion}.

The function $\fol_{G,S}(n)$ is defined as the minimum of cardinalities 
of the sets $V$ such that $\#\partial_{S}V/\#V\le1/n$; this function
is called \textit{F{\o}lner function} of $G$. It is well defined
whenever $G$ is a finitely generated amenable group.

Given a finite generating set $S$ of $G$, its \textit{growth function}
$v_{G,S}(n)$ counts the number of elements $g\in G$ such that $l_{G,S}(g)\le n$.

Given metric spaces $(X,d_{X})$ and $(Y,d_{Y})$, a map $\alpha$
from $X$ to $Y$ is a \textit{$(\kappa,C)$-quasi-isometric embedding}
if there exist positive constants $\kappa$, $C$ such that for any
$x_{1},x_{2}\in X$ it holds 
\[
\frac{1}{\kappa}d_{X}(x_{1},x_{2})-C\le d_{Y}(\alpha(x_{1}),\alpha(x_{2}))\le\kappa d_{X}(x_{1},x_{2})+C.
\]

This map is said to be a \textit{$(\kappa,C)$-quasi-isometry} if in addition $Y$ is at
distance bounded by $C$ from $\alpha(X)$. In this case, spaces $\left(X,d_{X}\right)$
and $\left(Y,d_{Y}\right)$ are called \textit{quasi-isometric}. If
$\alpha$ is bijective and $C=0$,
then the spaces are said to
be \textit{bi-Lipschitz equivalent}. If we consider a finitely generated
group equipped with word metric with respect to various choices of
a finite generating set, then the identity map is clearly a bi-Lipschitz
equivalence. An embedding of a finite index subgroup in a group is
clearly a quasi-isometry. 

Given two nondecreasing functions $f,g$ defined on $\mathbb{N}$,
we write $f\lesssim g$ if there exist constants $C>0$ such that
$f(x)\le Cg(Cx)$. We say $f$ and $g$ are equivalent, $f\simeq g$
if both $f\lesssim g$ and $g\lesssim f$ hold. It is clear that the
asymptotics of the growth function do not depend on the choice of
a finite generating set; that is, the functions are equivalent if
the spaces are quasi-isometric. It is not difficult to see that the
F{ø}lner functions are equivalent for quasi-isometric groups (or
more generally for quasi-isometric discrete metric spaces).

\subsection{Various smallness conditions}

In this section we recall various notions of ``smallness'' for finitely
generated amenable groups. One of these conditions, diffusiveness,
was already discussed in the Introduction. We have also discussed
the notion of F{\o}lner function , and one of the smallness conditions
is that  the F{\o}lner function is equivalent to the growth function
of a group; an a priori stronger condition is to say that the group
admits F{\o}lner sets inside balls of linear radius. An even stronger
(a priori) condition is to say that a group admits controlled F{\o}lner pairs. 
This notion of F{\o}lner pairs was introduced in Coulhon,
Grigoryan and Pittet \cite{CGP} to produce lower bounds on return
probabilities. Denote by $\mu$ the step distribution of the random
walk, then its $n$-th convolution power $\mu^{n}$ is the random
walk distribution at time $n$. The return probability $\mu^{n}(e)$
is the probability that the random walk returns to identity $e$ after
$n$ steps.


Now we recall the definition of F{\o}lner pairs. A sequence $(F'_{n},F_{n})$
of pairs of finite subsets of $G$ with $F'_{n}\subset F_{n}$ is
called a sequence of \textit{F{\o}lner pairs} adapted to an increasing
function $\mathcal{V}(n)$ if there is a constant $C<\infty$ such
that for all $n$, we have 
\begin{description}
\item [{(i)}] $\#F_{n}\le C\#F'_{n}$, 
\item [{(ii)}] $d(F'_{n},G\setminus F_{n})\ge n$, 
\item [{(iii)}] $\#F_{n}\le\mathcal{V}(Cn)$. 
\end{description}
The existence of a sequence of F{\o}lner pairs implies that $\fol_{G}(n)\lesssim\mathcal{V}(n)$.


The notion of controlled F{\o}lner pairs appears in \cite{tessera}.
We say a sequence of pairs of finite subsets $(F'_{n},F_{n})$ with
$F'_{n}\subset F_{n}$ is a sequence of \textit{controlled F{\o}lner
pairs} if they satisfy (i) and (ii) as above, and 
\begin{description}
\item [{(iii')}] $F_{n}\subset B(e,Cn)$. 
\end{description}
From the definition it follows that the controlled F{\o} lner pairs are adapted
to the volume growth function of the group. One says that a group
admits a subsequence of controlled F{\o}lner pairs if there is an
infinite subsequence $(n_{i})$ and pairs $(F'_{n_{i}},F_{n_{i}})$
which satisfy (i), (ii) and (iii').

It is known that admitting controlled F{\o}lner pairs implies diffusiveness,
and moreover controlled F{\o}lner pairs on some scales implies diffusiveness
on corresponding time scales (see \cite{erschlerzheng}, Lemma 4.5).

\subsection{Approximations of finitely generated groups}

\begin{defn}\label{def:strongappr} We say that a pointed metric
space $\left(M,d_{M},o\right)$ is a $(1,C)$-almost isometric approximation
of a pointed metric space $\left(M',d_{M'},o'\right)$ on the scale
$R$, if there is a $(1,C)$-quasi-isometry $f_R$ from the ball of radius $R$ around $o'$ in $M'$ to
the ball of the same radius around $o$ in $M$, sending $o'$ to $o$.
We say that a sequence of metric spaces $\left(M_{i},d_{M_{i}},o_{i}\right)$ is
an almost isometric approximation to $\left(M',d_{M'},o'\right)$,
if there exists a sequence $R_{i}\to\infty$ and constants $C_{i}$
with $C_{i}/R_{i}\to0$ such that $(M_{i},o_i)$ is a $(1,C_{i})$-almost
isometric approximation of $(M',o')$ on the scale $R_{i}$. 
\end{defn}

A particular case of an almost isometric approximation for groups
is taking quotient groups with finite kernel.

\begin{rem}[Finite quotients] Let $S$ be a generating
set of $G'$. Suppose that $H$ is a finite normal
subgroup of $G'$, $H$ is of diameter $C$ under the word metric $l_S$.
Let $G=G'/H$. Then $G$ is a $(1,C)$-almost isometric approximation
of $G'$ for all scales $R\ge1$, where the group $G$ is equipped
with the image of $S$ under the quotient map. \end{rem}


In the context of taking quotients with finite kernels, note the following
relation between F{\o}lner sets.

\begin{claim}Let $S$ be a generating
set of $G'$.
Suppose that $H$ is a finite normal subgroup of $G'$, $H$ of diameter 
$C$ under the word distance $l_S$, $G=G'/H$. If $G$ admits $\varepsilon$-F{\o}lner sets (or,
respectively, $\varepsilon$-F{\o}lner couples) inside the ball of
$R$, then the $G'$ admits $\varepsilon$-F{\o}lner sets (respectively
$\varepsilon$-F{\o}lner couples) inside the ball of radius $R+C$.


\end{claim}
\begin{proof}
Indeed, take a preimage of F{\o}lner set (or a F{\o}lner couple)
under the quotient map $G'\to G'/H$. Observe that $\varepsilon$-F{\o}lner
sets (or F{\o}lner couples) remain $\varepsilon$-F{\o}lner set.
Observe also that the preimage of the ball of radius $R$ in $G$
is inside the ball of radius $R+C$ in $G'$. 
\end{proof}
We give some comments on various kinds of approximations of groups.
First, we recall the notion of the Cayley-Grigorchuk topology: finitely
generated groups with marked generating set of the same cardinality
are by definition close in this topology if large balls in the Cayley
graphs with respect to these generating sets are isomorphic as labelled
graphs. If $\left(G_{i},S_{i}\right)$ converges to $\left(G,S\right)$
in the Cayley topology, then there is a sequence $r_{i}\to\infty$
such that the balls of radius $r_{i}$ in the Cayley graphs of $G,G_{i}$
are isometric. Thus this is a particular case of an almost isometric
approximation discussed in Definition \ref{def:strongappr}.

We mention that there are many interesting situations when this convergence
and hence isometric approximation on certain scales can happen: for
Wilson groups of non-uniform exponential growth \cite{wilson2004}
and, to our knowledge, in all known groups of non-uniform exponential
growth \cites{bartholdi2003, wilson2, nekrashevych2010, nekrashevych2014,
baer2015}. We recall that a group $G$ is said to have non-uniform
exponential growth, if the growth function is exponential but for each $\varepsilon$
there exists a generating set $S$ with the exponential growth rate
\[
\mathbf{v}_{G,S}=\lim_{n\to\infty}v_{G,S}(n){}^{1/n}\le(1+\varepsilon).
\]


Grigorchuk used the Cayley topology to prove the existence of intermediate
growth groups whose growth functions are greater than a given subexponential
function $F(n)$ on some scales. The argument compared these groups
with certain solvable groups of exponential growth; see \cite{grigorchuk85}.
We mention that \cite{grigorchuk85} seems to be the first paper that
used the Cayley topology to prove the existence of finitely generated
groups with new asymptotic phenomena; that is why the Cayley topology
is also called the Cayley-Grigorchuk topology. Grigorchuk groups $G_{\omega}$
are indexed by $\omega\in\{0,1,2\}^{\mathbb{N}}$. 
By construction, the ones corresponding to constant sequences are
isomorphic to the infinite dihedral group. 
He also has introduced a construction of groups $\tilde{G}(\omega)$,
which, for $\omega$ not eventually constant, are equal to $G_{w}$.
But $\tilde{G}_{000...}$ is the limit of $G_{\omega}$, along a sequence
of $\omega$ not eventually constant and $\omega\to0^{\infty}$. Write
$H=\tilde{G}_{000...}$, it is virtually solvable of exponential growth.
Suppose that $\omega=(\omega_{j})_{j=1}^{\infty}$ admits a long string
of $0$'s: $\omega_{k}\omega_{k+1}\dots\omega_{k+\ell_{k}}=00\dots0$.
In \cite{grigorchuk85}, $G_{\omega}$ is compared to the product
of $2^{k}$ copies of $H$: there is a map $\phi_{k}:G_{\omega}\to H^{2^{k}}$
with an upper bound controlling the word metric $l_{G_{\omega}}(g)\le Al_{H^{2^{k}}}(g)+B$
for $g$ satisfying $l_{G_{\omega}}(g)\le2^{k+\ell_{k}-1}$, where
the constants $A,B$ depend on $k$ but not $\ell_{k}$. Here, one
does not have good control over $A,B$, and the comparison of $H^{2^{k}}$
to $G_{\omega}$ on the scale $2^{k+\ell_{k}}$ is not an almost isometric
approximation in the sense of Definition \ref{def:strongappr}.

In the next section, we recall a construction of elementary amenable
groups by Olshanskii, Osin and Sapir (OOS groups) \cite{olshosinsapir},
which is essential for the proof of Theorem \ref{thm:subgroupsid}.
We mention that OOS groups are close to a free group on some scales:
more precisely, to virtually free group, but in their approximation
the index of free subgroup grows. When we compare these groups with
a free group (equipped with a free generating set), the multiplicative
constants in the definition of the quasi-isometry are not bounded, so
we are not in the context of Definition \ref{def:strongappr}. The
same happens for generalized OOS groups which we study in this paper.
Another approximation phenomenon for these groups 
is that on some other scales, they can be approximated almost isometrically
by the one-dimensional lamplighter. 




Take four points $x_{1}$, $x_{2}$, $x_{3}$, $x_{4}$ in $M$, and consider
the three possible sums $d_{M}(x_{1},x_{2})+d_{M}(x_{3},x_{4})$, $d_{M}(x_{1},x_{3})+d_{M}(x_{2},x_{4})$,
$d_{M}(x_{1},x_{4})+d_{M}(x_{2},x_{3})$. If the difference between
the largest of these three numbers and the middle one is at most $2\delta$,
for all possible choices of $x_{1}$, $x_{2}$, $x_{3}$, $x_{4}$,
then the metric space $M$ is said to be $\delta$-hyperbolic.

A finitely generated group is said to be hyperbolic, if there exists
a constant $\delta$ such that the group, endowed with its word metric,
is $\delta$-hyperbolic. It is well-known that if two quasi-isometric
geodesic metric spaces are hyperbolic, and one of them is $\delta$-hyperbolic,
then for some $\delta'>0$ the other one is $\delta'$-hyperbolic.
In particular, the hyperbolicity of a groups does not depend on the
choice of (a finite generating set and) a word metric on the group.
It is known that the hyperbolicity of a group is recognizable by looking
at a large ball in this group. (Apparently, this was a starting point
for the theory of hyperbolic groups). And this observation leads to
the following:
\begin{claim}
Given a finitely generated group $G'$, $\delta>0$, and $C\ge0$
, there exists $R>0$ such that the following holds. Suppose there
exists a $\delta$-hyperbolic group $G$ that is a $(1,C)$-almost
isometric approximation of $G'$ on the scale $R$, then $G'$ is
hyperbolic.
\end{claim}

\begin{proof}

If $G'$ is hyperbolic, than the statement if immediate.
If not, choose 4 points that violates $2 \delta +4C$-hyperboliciy condition, that is, the largest and second largest 4-points sums differ by more  than $2 \delta +4 C$.

Take $R$ large enough so that the ball of radius $R$ contain these 4 points.  By $(1,C)$-almost isometric approximation conditions, all 3 sums (for the 4 points) change by at most $2C$.
This implies that the largest sum remains largest, and that the difference of the largest to the second largest is still greater than $2\delta$.

\end{proof}

\subsection{Lacunary hyperbolic groups}


Recall that a group is hyperbolic if and only if each of its asymptotic
cones is a real tree, see \cite{gromovhyperbolic}. Lacunary hyperbolic
groups can be defined as groups that admit a sequence of scales $n_{i}$
such that the asymptotic cones (defined as ultralimits) of $(G,d_{G}/n_{i})$
are real trees. Our current understanding of lacunary hyperbolic groups
is mainly due to the work of Olshankii, Osin, Sapir \cite{olshosinsapir}.
Consider a sequence of groups
$G_i$ with generating sets $S_i$ of the same cardinality and epimorphisms
$G_i \to G_{i+1}$ mapping $S_i$ onto $S_{i+1}$.
Let $G$ be a direct limit for this sequence.
The injectivity radius $G_{i} \to G_{i+1}$ is the maximal radius of a ball around the identity such that
the restriction of 
the map from $G_i$ to $G_{i+1}$ to the ball of this radius is injective.
Then by equivalent characterizations of lacunary hyperbolicity 
in \cite[Theorem 1.1]{olshosinsapir}, $G$ is lacunary hyperbolic if and only if $G$ is the direct limit 
of a sequence of hyperbolic groups $G_1\to G_2 \to G_3 \cdots$
such that the hyperbolicity constant $\delta(G_i)$ is asymptotically $o(R_i)$, where $R_i$ is the injectivity radius of the epimorphism $G_i \to G_{i+1}$.

Examples of lacunary hyperbolic groups that are not hyperbolic include
some infinitely presented small cancellation groups \cite{thomasvelickovic};
this class is rich and contains groups with various asymptotic properties
as shown in \cite{olshosinsapir}: including elementary amenable examples
(OOS groups cited above), some groups with infinite center, Tarski
monsters. 

\section{Generalised OOS groups}

We describe a generalization of elementary amenable OOS groups. These
groups will be defined recursively; they will turn out to be quotients
of OOS groups cited above. 
The construction in \cite{olshosinsapir}, recursively, ensures that
the group is close (up to finite, growing, index) to a virtually free
group on a subsequence of scales. We consider a prime number $p$.
Our aim is to ensure that on another
subsequence of scales that the group is close, up to a finite (but
growing in size) kernel to the lamplighter group $\Z\wr\Z/p\Z$. More
precisely, the constructed group, on a sequence $(R_{n})$ of scales,
will be $(1,J_{n})$-almost isometric to lamplighter $\Z\wr\Z/p\Z$,
with growing constants $J_{n}\ll R_{n}$.

We start by taking $G_{0}$ as the semidirect product of the free
product of countably many copies of $\Z/p\Z$ (indexed by $\Z$) with
$\Z$, where $\Z$ acts by shift. Denote by $b_{0}$ the generator
$+1$ of the copy $\Z/p\Z$ indexed by $0$ in the free product, and
$t$ be the generator of $\mathbb{Z}$. Then $G_{0}$ is generated
by $b_{0}$ and $t$. In what follows, all quotient groups of $G_{0}$
(in particular including the lamplighter group $\Z\wr\Z/p\Z$) are
marked with the image of this generating set, still denoted by $b_{0}$
and $t$.

Recursively in each step, having defined $G_{n-1}$, we define auxiliary
groups in the following order: $B_{n},\Gamma_{n},W_{n}$, which in
turn define the next group $G_{n}$. The group $G$ will be taken
as a direct limit of $G_{n}$. 

We will have 
\[
G_{n}\hookleftarrow W_{n}\hookrightarrow\Gamma_{n}\to B_{n},
\]
where $\to$ denotes a quotient map and $\hookleftarrow$ and $\hookrightarrow$
denote inclusions as a subgroup.

The main properties of the construction will be reflected in groups
$\Gamma_{n}$ and $G_{n}$. These groups will be generated by two
elements. We denote them by $b_{0}$ and $t$ in both $\Gamma_{n}$ and $G_{n}$.
The corresponding generators of the limiting group $G$ will also
be called $b_{0}$ and $t$. We mention that the sequence $G_{n}$,
marked with generators $b_{0}$ and $t$, will converge not only as
a direct limit, but also in the Cayley-Grigorchuk topology to $G$.
It is essential for our construction that $\Gamma_{n}$ also converges
in the Cayley-Grigorchuk topology to $G$ (but not as a direct limit).

The auxiliary group $\Gamma_{n}$ will be a ``quasi-lamplighter'':
it has a finite normal subgroup such that the quotient group is $\Z\wr\Z/p\Z$.
The diameter of this normal subgroup will be denoted by $J_{n}$.
Our construction will ensure that there exists a radius $R_{n}$ much
larger than $J_{n}$, such that balls of radius $R_{n}$ coincide
in the groups $G$ and $\Gamma_{n}$, where both are equipped with
the generating set $b_{0}$ and $t$.

The group $G_{n}$ will be a virtually-free group, more precisely,
$G_{n}$ will admit a free subgroup of index 
$I_{n}$. We will show that there exists a radius $R_{n}'$, much
larger than $I_{n}$, such that the balls of radius $R_{n}'$ in the
limiting group $G$ and the group $G_{n}$ will coincide.

For both $\Gamma_{n}$ and $G_{n}$, we will have that the map $b_{0}\mapsto0,$
$t\mapsto t$ gives a homomorphism to $\mathbb{Z}=\left\langle t\right\rangle $.


The definition of the groups will depend on rapidly increasing sequences
of numbers $k_{n}$, $c_{n}$, and $\ell_{n}$ satisfying some relations
to be specified later. The order of choosing parameters can be summarized
as follows. Having constructed $G_{n-1}$, which by its definition,
is virtually free, we first choose a number $k_{n}$ which is a power of $p$.
Denote by $F_{n-1}$ a free subgroup in $G_{n-1}$ with index $I_{n-1}=[G_{n-1}:F_{n-1}]<\infty$.
The choice of $k_{n}$ will satisfy a constraint which only involves
the index $I_{n-1}$.
Then we choose a number $c_{n}$, which will satisfy a lower bound
that depends only on $G_{n-1}$ and $k_{n}$. The input $\left(G_{n-1,}k_{n},c_{n}\right)$
defines the auxiliary groups $B_{n},\Gamma_{n}$. Recall that the
group $\Gamma_{n}$ defines the number $J_{n}$, which is the diameter 
(with respect to the word metric on $\Gamma_n$)
of the kernel of the projection to the lamplighter group. Finally, choose $\ell_n$ to be a power of $p$
such that $k_n|\ell_n$ and $\ell_{n}$ will satisfy a lower bound that depends only
on $J_{n}$. The input $\left(G_{n-1},k_{n},c_{n},\ell_{n}\right)$
defines $G_{n}$. 




\textbf{Construction of $B_{n}$}

Suppose that we have defined $G_{n-1}$ in the previous step, satisfying the following properties.
The $G_{n-1}$ is residually finite $p$.
It is marked with two generators $b_{0}$ and $t$, 
and moreover $G_{n-1}$ admits a projection 
to $\Z$, sending $b_{0}$, 
to $0$ and $t$ to the generator of $\mathbb{Z}$.
Then the kernel of the projection $G_{n-1}\to\Z$  is generated
by $b_{0}$ 
and its conjugates by $t$ 
that is, 
\[
b_{i}=t^{i}b_{0}t^{-i}\mbox{ for }i\in\Z.
\]

Consider the ball of radius $2k_n$ around the identity of $G_{n-1}$. Since $G_{n-1}$ is residually 
finite $p$, there is a finite $p$-group $P_n$ and a homomorphism $q_n:G_{n-1}\to P_n$
such that $\ker q_n \cap B_{G_{n-1}}(e,2k_n)={e}$. 
In particular, $q_n(t^{m})\neq e$ for $m\in{1,2,\cdots,2k_n}$. 
Let $k_n'$ be the order of $q_n(t)$ in the finite group $P_n$. Then $k_n'\ge 2k_n$, and moreover 
the images of $b_i$ satisfy the periodic relations $q_n(b_{i+k_n'})=q_n(b_i)$ for all $i\in \Z$.
Consider the subgroup of $P_n$ generated by $q_n(b_i)$, $i\in\Z$, that is, the image of 
$\ker(G_{n-1}\to \Z)$ under $q_n$. It is also a finite $p$-group, denote by $c_n$ its nilpotency class.
Now define a quotient group $V_n$ of $\ker(G_{n-1}\to \Z)$ by imposing the periodic relations
$b_{i+k_n'}=b_i$ for all $i\in \Z$ and the nilpotency relations that all brackets in $b_{i}$, $0\le i\le k_{n}'-1$ of length $c_n+1$ vanish. 
Observe that $\Z/k_{n}'\Z$ acts on $V_{n}$ (by a cyclic shift
on the indices of $b_{i}$). We define $B_{n}$ to be the corresponding
cyclic extension of $V_{n}$, $B_{n}=V_{n}\rtimes\left(\Z/k_{n}'\Z\right)$.
Then by definitions, we have that the quotient map $q_n:G_{n-1}\to P_n$ factors through $B_n$. 

\textbf{Construction of $\Gamma_{n}$.}

Define $\Gamma_{n}$ to be the subgroup of $B_{n}\times\Z\wr\Z/p\Z$
that is generated by the two elements $(b_{0},b_{0})$ and $(t,t)$.
We still denote these two generators of $\Gamma_{n}$ by $b_{0}$
and $t$. Such a group $\Gamma_{n}$ is by definition {\it a diagonal
subproduct} of marked groups $B_{n}$ and $L=\Z\wr\Z/p\Z$. We denote
the generators of $L$ also by $b_{0}$ and $t$. By definition,
it is clear that $\Gamma_{n}$ maps onto $L$. We denote
the kernel by ${\rm Ker}_{n}$ and its diameter by $J_{n}$. 
In lamplighter $L$ the subgroup generated by conjugates
of $b_{0}$ under $\left\langle t\right\rangle $ is abelian, and
in $B_{n}$ the subgroup generated by $\left\langle t\right\rangle $-conjugates
of $b_{0}$ is the finite nilpotent $p$-group $V_{n}$. It follows
that in $\Gamma_{n}$, the subgroup generated by $\left\langle t\right\rangle $-conjugates
of $b_{0}$ is nilpotent of step $c_{n}$.

\textbf{Construction of $G_{n}$. }

Choose a (large) constant $\ell_{n}$ which is a power of $p$ and divisible by $k_n'$.
Assume that 
$\ell_n$ is greater or equal that  the length of every defining relator in a fixed finite presentation of
$G_{n-1}$ on the generators $b_0,t$.
Denote by $W_{n}$ the subgroup
of $\Gamma_{n}$ generated by 
$b_{0},b_{1},\ldots,b_{\ell_{n}}$. By
the definition of $\Gamma_{n}$, we have that $W_{n}$ is a finite
nilpotent $p$-group. We consider subgroups $W_{n}^{+}$ and $W_{n}^{-}$
generated by $b_{0},\dots,b_{\ell_{n}-1}$ and $b_{1},\ldots,b_{\ell_{n}}$
respectively. By construction, it is clear that $W_{n}^{+}$ and $W_{n}^{-}$
are isomorphic by a shift of the indices.

Now we define $G_{n}$ as the HNN-extension of $W_{n}$, with respect
to the isomorphism of its subgroups $W_{n}^{+}$ and $W_{n}^{-}$.
Denote by $t$ the generator corresponding to the infinite cyclic
element in this HNN-extension. Its action is by shift on $b_{i}$.
By its definition, $G_{n}$ is generated by $t$ and $b_{0}$. Observe
that $W_{n}^{+}$ and $W_{n}^{-}$ are proper subgroups of $W_{n}$
(it is clear that $b_{0}$ is not in $W_{n}^{-}$). Observe that the sume of the indices  of $W_{n}^{+}$
and $W_{n}^{-}$ in $W_{n}$ is at least $2p \ge 4$.

and thus $G_{n}$
is virtually  free non-Abelian. 




\begin{claim}
The group $G_{n}$ is residually finite $p$. 
\end{claim}

\begin{proof}
By its definition, $G_{n}$ is an HNN-extension of the finite $p$ group $W_n$ with respect to the shift $W_n^{+}\to W_n^{-}$. Recall that $k_n$ and $\ell_n$ are powers of $p$ with $k_n|\ell_n$. Take the finite quotient $L_{p\ell_n}=(\Z/p\ell_n\Z)\wr (\Z/p\Z)$ of the lamplighter group $L$, 
and consider the image of $\Gamma_n$ in $B_n\times L_{p\ell_n}$ under the projection. 
Then the projection restricted to $W_n$ is injective, and the conjugation by the image of the cyclic generator $t$ agrees with the shift.   
Hence, the HNN pair defining $G_n$ embeds into a finite $p$-group with the associated isomorphism induced by an inner automorphism. It follows that $G_n$ is residually finite $p$ \cite{higman64}. 
\end{proof}
\begin{lem}
\label{lem:GnGn+1} Given the group $G_{n-1}$ (which by its construction
defined parameters up to index $n-1$), and a number 
$k_{n}$ which is a power of $p$, in the construction above if $\ell_n\ge pk_n$, 
then the balls of radius $k_{n}$ in $G_{n-1}$ and $G_{n}$ coincide.
Moreover, $G_{n}$ is a $(1,J_{n})$-almost isometric approximation
of $\Z\wr\Z/p\Z$ on the scale $\ell_{n}/2$; here we consider the
word metric of $G_{n}$ corresponding to the generators $b_{0}$ and
$t$. 
\end{lem}

Recall that by construction, $J_{n}$ depends only on parameters up
to $n-1$ and $k_{n},c_{n}$ (and does not depend on $\ell_{n}$). 
\begin{proof}
The lemma follows from the following claims: 
\begin{claim}
\label{claim:k_nBn} The balls of radius $k_n/2$
around the identities 
of $G_{n-1}$ and $\Gamma_{n}$ equipped with the words metrics of these groups
coincide as metric spaces. 
\end{claim}

\begin{proof}

Recall that the quotient map $q_n:G_{n-1}\to P_n$ factors through $B_n$, 
and $\ker(q_n)\cap B_{G_{n-1}}(e,2k_n)=\{e\}$.
Since $q_n$ factors through the marked epimorphism $G_{n-1}\to\Gamma_n$, two elements of the ball of radius $k_n$ with the same image in $\Gamma_n$ differ by an element of $\ker q_n$ of length at most 
$2k_n$. Thus they are equal, and the marked epimorphism maps the  ball of radius $k_n$ bijectively onto the corresponding ball in $\Gamma_n$.
The map also restricts to a bijection on the balls of radius $k_n/2$.
To check the labelled edges, take two vertices represented by words
$u,v$ of length at most $\lfloor k_n/2\rfloor$. If their images in
$\Gamma_n$ are joined by an edge labelled $s$ from $u$ to $v$, then
$usv^{-1}$ represents an element of $\ker(q_n)$ of length at most
$2\lfloor k_n/2\rfloor+1\le 2k_n$. Hence $usv^{-1}=e$ in $G_{n-1}$,
so the same labelled edge is present there. The marked map preserves
edges in the other direction, so the two balls of radius $k_n/2$
coincide as labelled graphs.

\end{proof}
\begin{claim}\label{claim:lnGn} 
The balls of radius $\ell_{n}/2$ in $G_{n}$
and $\Gamma_{n}$ equipped with the word metric of these groups coincide as metric spaces. 
\end{claim}

\begin{proof}
Recall that $G_{n}$ is defined as an HNN-extension of the subgroup
$W_{n}=\left\langle b_{0},\ldots,b_{\ell_{n}}\right\rangle $ of
$\Gamma_{n}$, with respect to the isomorphism of its subgroups $W_{n}^{+}$
and $W_{n}^{-}$. Then $\Gamma_{n}$ is a quotient group of $G_{n}$.
Consider an element $g$ in the kernel of the mapping from  $G_{n}$ to $\Gamma_n$ of 
length $\le 2 \ell_{n}$ with respect to generators $b_{0},t$ of $G_{n}$.
Write a word of length at most $2\ell_n$ representing $g$ as
$t^{a_0}b_0^{\epsilon_1}t^{a_1}\cdots
b_0^{\epsilon_m}t^{a_m}$, where $\epsilon_j\in\{-1,1\}$.
Since $g$ maps to the identity in $\Gamma_n$, the exponent sum
$\sum_{r=0}^m a_r$ is zero. Also, $\sum_{r=0}^m |a_r|\le 2\ell_n$,
so the positive $a_r$ sum to at most $\ell_n$ and the negative
$a_r$ sum to at least $-\ell_n$. Rewriting the word as
$\prod_{j=1}^m b_{i_j}^{\epsilon_j}$ gives
$i_j=a_0+\cdots+a_{j-1}$. For $j<k$, we have
$i_k-i_j=a_j+\cdots+a_{k-1}$, hence $|i_k-i_j|\le\ell_n$.

If $m=0$, the exponent sum condition gives $g=e$. Otherwise, let
$a=\min_j i_j$. Then
\[
t^{-a}gt^a=\prod_{j=1}^m b_{i_j-a}^{\epsilon_j}\in W_n,
\]
since $0\le i_j-a\le\ell_n$. The quotient map $G_n\to\Gamma_n$
restricts to the inclusion of $W_n$ in $\Gamma_n$. Since
$t^{-a}gt^a$ maps to the identity, it follows that $g=e$.

We conclude that
$\ker(G_n\to\Gamma_n)\cap B_{G_n}(e, 2 \ell_n)=\{e\}$.
Write \(q:G_n\to\Gamma_n\) for the quotient map. It maps the ball of  radius $(\ell_n/2)$  onto the corresponding ball. For $x,y\in B_{G_n}(e,\ell_n/2)$,
let $u$ be a shortest word from $q(x)$ to $q(y)$ in $\Gamma_n$. Then $|u|\le\ell_n$, and $xuy^{-1}$ lies in $\ker q$ and has length at most $2\ell_n$. Thus $xu=y$, so $d_{G_n}(x,y)\le d_{\Gamma_n}(q(x),q(y))$. The reverse inequality holds because $q$ is $1$-Lipschitz.


\end{proof}

\begin{claim}
\label{claim:additivearrow} Equipped with generating sets $\left(b_{0},t\right)$,
$\Gamma_{n}$ is a $(1,J_{n})$-almost isometric approximation of
the lamplighter group $\Z\wr\Z/p\Z$ on all scales. 
\end{claim}

\begin{proof}
By its definition, $\Gamma_{n}$ is mapped on $\Z\wr\Z/p\Z$ with
a finite kernel of diameter $J_{n}$. 
\end{proof}
The statement that balls of radius $k_{n}$ centered at identities
of $G_{n}$ and $G_{n-1}$ coincide follows by combining claims \ref{claim:k_nBn}
and \ref{claim:lnGn}. Using again Claim \ref{claim:lnGn} we know
that the balls of radius $\ell_{n}/2$ in $G_{n}$ and $\Gamma_{n}$
coincide, and then the $(1,J_{n})$-almost isometric approximation
property on scale $\ell_{n}/2$ follows from Claim \ref{claim:additivearrow}.
This completes the proof of the lemma. 
\end{proof}

Given a group $G$ equipped with a finite generating set $S$,  
the isoperimetric constant  $h(G)$ is defined as
\[
h(G,S)=\inf_{V\neq\emptyset}\frac{\#\partial_{S}V}{\#V}.
\]
Isoperimetric constants of groups (or graphs) are  also referred to as the Cheeger constant. 
We will use the following simple bounds
for virtually free groups. 
\begin{claim}\label{delta-const}
There exist a function 
$h_{0}:\mathbb{N}\to(0,\infty)$ such that the following is true. 
Suppose $G=\left\langle S\right\rangle $
admits a finite index subgroup $H$ such that $H$ is a free group
of rank at least 2. Then $h(G,S)\ge h_{0}([G:H])$.
\end{claim}

\begin{proof}
Recall that if $H$ is a finite index subgroup of $G$, then one can
find a set of Schreier generators for $H$ whose word length in $G$
is bounded by $2D+1$, where $D$ is the diameter of the Schreier
graph $H\setminus G$. Thus, if $G$ admits a free subgroup $H$ of
index $I$, then the Schreier generators contain two non-commuting elements $a$ and $b$. We denote by $T =\{a,b\}$, and  $H'$ denotes the subgroup generated by $a$ and $b$.
 It is clear that $H'$ is a free group group on two generators.
generate a free subgroup on two generators.
The free group $\left(H',T\right)$ has isoperimetric constant
$2/3$.
The claim on $h(G,S)$ follows from bounds on 
F{\o}lner function of subgroups, e.g.,
\cite[Lemma 4]{erschlerisoperimetric}, indeed the proof of Lemma 4 in this case yields an explicit bound that $h_0(I)$ can be taken as
$ \frac{2/3}{4(2I-1)}=\frac{1}{6(2I-1)}$.

\end{proof}
In our construction above, we need to choose sequences $k_{n},\ell_{n}$
that grow sufficiently fast. Now we specify sufficient conditions
for the rapid growth of these parameters and our conclusion for the
limiting group $G$. Recall that each $G_{n}$ is a virtually free
group, denote by $I_{n}$ the minimal index such that $G_{n}$ admits
a free subgroup of such an index. Recall that the number $J_{n}$
denotes the diameter of the kernel of the projection of $\Gamma_{n}$
onto $\Z\wr\Z/p\Z$; $\ell_{n}$ is chosen after $\Gamma_{n}$ is defined. Denote
by $\delta(G,S)$ the hyperbolicity constant of the Cayley graph $(G,S)$.

\begin{prop}\label{lacdiffusive}
In the construction, if the choices satisfy that for all $n$, $\max\{k_{n},J_{n}^{2}\}<\ell_{n}<k_{n+1}$,
and
\[
\lim_{n\to\infty}\frac{\delta(G_n,S)}{k_{n+1}}=0.
\]
then the limiting group $G$ satisfies that
\begin{itemize}
\item $G$ is lacunary hyperbolic; 
\item $G$ is lacunary diffusive. 
\end{itemize}
\end{prop}

\begin{proof}
We first explain that $G$ is lacunary hyperbolic by verifying the
characterization in \cite[Theorem 3.3 (3)]{olshosinsapir}. Indeed,
$G$ is the direct limit of the sequence $G_{1}\to G_{2}\to G_{3}\to\ldots$,
and by Lemma \ref{lem:GnGn+1}, the injectivity radius
of the map $G_{n}\to G_{n+1}$ is bounded from below by $k_{n+1}$
By our choice of parameters, $k_{n+1}\gg\delta(G_{n},S)$,
thus the condition $\delta_(G_n,S)$ divided by the injectivity radius
of $G_{n}\to G_{n+1}$ converges to $0$ is verified.

Next we show an upper bound on the random walk drift using the almost
isometric approximation properties. Denote by $(W_{t})_{t=0}^{\infty}$
a simple random walk on $G$. By the injectivity radius bounds, at
time $t$, we may consider the same random walk on $G_{n}$, where
$k_{n+1}/2>t$. By Claim \ref{claim:lnGn}, the random walk remains
the same as the one on $\Gamma_{n}$, for $t\le\min\{\ell_{n}/2,k_{n+1}\}$.
Now we use the fact that $\Gamma_{n}$ projects onto the lamplighter
$\Z\wr\Z/p\Z$ with a finite kernel of diameter $J_{n}$. Then by Lemma
\ref{lem:GnGn+1} and Claim \ref{claim:lnGn}, we have the upper bound
that for $g\in G$,
\[
\left|g\right|\le\left|\bar{g}\right|+J_{n},\ \mbox{if }|g|\le\min\{\ell_{n}/2,k_{n+1}/2\},
\]
where $\bar{g}$ denotes the projection of $g$ to $\Z\wr\Z/p\Z$.
Recall that on the lamplighter, the drift function satisfies the diffusive
bound that there exists a constant $C_{0}$ for all $t>0$,

\[
\mathbb{E}[|\bar{W}_{t}|]\le C_{0}t^{1/2}.
\] 
Thus, along the subsequence of times $\left(\ell_{n}/2\right)$, we
have
\[
\mathbb{E}\left[|W_{\ell_{n}/2}|\right]\le C_{0}\ell_{n}^{1/2}+|J_{n}|\le(C_{0}+1)\ell_{n}^{1/2}.
\]
\end{proof}
We also mention that by a similar argument, using that fact that the
lamplighter group $\Z\wr\Z/p\Z$ is $(1,J_{n})$-almost isometrically
approximated by $G_{n}$ (and hence by $G$) on the scale $\ell_{n}/2$,
we can conclude that our group satisfies other lacunary smallness
conditions, such as the existence of controlled F{\o}lner couples and the
slow return probability of random walks on some scales.

Next we explain that this construction provides a continuum family
of non-quasi-isometric equivalent groups. For this purpose, we adapt
an argument, originally due to Grigorchuk in \cite[Section 7]{grigorchuk85},
where it is shown that there exists a continuum of groups with mutually
non-equivalent growth functions. 

\begin{prop}\label{fastslow}
Given a function $F:\mathbb{N} \to \mathbb{N}$, 
there exists a sequence of integer numbers
$A_{1},A_{2},A_{3},A_{4},\dots$, with $A_{2i}/A_{2i-1}\to\infty$
and a family of generalized OOS groups $G_{w}$, where $w=x_{1}x_{2}\ldots\in \{0,1\}^{\mathbb{N}}$, such that the following
holds. 

If $x_{i}=0$ then for any $n:A_{2i-1}<n<A_{2i}$ we have $\fol_{G_{w}}(n)>F(n)$. 

If $x_{i}=1$ then for any $n:A_{2i-1}<n<A_{2i}$ we have
\[
\fol_{G_{w}}(n)\le(2p)^{2n}.
\]
\end{prop}
\begin{proof}

In what follows, the groups we consider are marked with two fixed generators
from the construction, and we omit reference to the generating set in
the notation. We will use the fact that with respect to the generating set
$\left\{ b_{0},t\right\} $, the F{\o}lner function of the lamplighter
group $\mathbb{Z\wr\mathbb{Z}}/p\mathbb{Z}$ is bounded from above
by $2np^{2n}$.

To start, first take $\left(k_{1},c_1,\ell_{1}^{(0)}\right)$ and
denote by $G_{1}^{(0)}$ the group with these parameters in
construction. Since $G_{1}^{(0)}$ is non-amenable, we have its
isoperimetric constant $h(G_{1}^{(0)})>0$. 

Denote by $\Gamma_{1}$ the auxiliary group in the construction, which
depends on the choice of  $k_{1}$. Recall that $\Gamma_{1}$
is a finite extension of the lamplighter, with the diameter of the
kernel denoted by $J_{1}=J(\Gamma_1)$. Then the cardinality of the 
kernel is bounded from above by $4^{J_n}$.
By lifting F{\o}lner sets from the quotient
lamplighter group, we have that for all $m\in\mathbb{N}$,
\[
\fol_{\Gamma_{1}}\left(m\right)\le 4^{J_1}\cdot2mp^{2m}.
\]
Then take $q_{1}$ to be large enough so that $4^{J_{1}}q_{1}\le2^{q_{1}}$.
Choose the number $A_{1}$ to be such that 
\[
A_{1}\ge2\max\left\{ \ell_{1}^{(0)},1/h\left(G_{1}^{(0)}\right),2q_{1}\right\} .
\]
Take $A_{2}=2A_{1}$ and $\ell_{1}^{(1)}$ a power of $p$ larger than $16A_{2}$. 
Let $G_{1}^{(1)}$ be the group defined by $\left(k_{1},\ell_{1}^{(1)}\right)$
in the construction. 

Recursively, suppose that we have chosen $k_{i},\ell_{i}^{(0)},A_{2i-1},A_{2i},\ell_{i}^{(1)}$
for $i\le n-1$. For a string $w=x_{1}\ldots x_{n-1}\in\{0,1\}^{n-1}$,
denote by $G_{n-1}^{(w)}$ the group constructed at step $n-1$ with
parameters $\left(k_{i},c_{i},\ell_{i}^{(x_{i})}\right)_{i=1}^{n-1}$.
In step $n$, take $k_{n}$ to be a power of $p$ such that 
\[
k_{n}\ge2\max_{m\in[A_{2n-3},A_{2n-2}]}F\left(m\right)+2\ell_{n-1}^{(1)}.
\]

Let $w=x_{1}\ldots x_{n}$ be a length $n$ string. 

First, we define $G_{n}^{(w)}$ for $w$ that ends with $0$ by choosing
$\ell_{n}^{(0)}\ge pk_{n}$ sufficiently large so that for every $w'\in\{0,1\}^{n-1}$
it is a valid choice
in the construction explained in this section.
Denote the minimal isoperimetric constant of the collection of
groups obtained so far
\[
h_{n}^{(0)}=\min_{w\in\{0,1\}^{n-1}\times\{0\}}h\left(G_{n}^{(w)}\right).
\]

Given $G_{n-1}^{(x_{1}\ldots x_{n-1})}$ and $k_{n},c_{n}$, we have defined
the auxiliary group $\Gamma_{n}^{(x_{1}\ldots x_{n-1})}$.
By comparing with the lamplighter group as before, we have that 
\[
\fol_{\Gamma_{n}^{(x_{1}\ldots x_{n-1})}}\left(m\right)\le 4^{J(\Gamma_n^{(x_{1}\ldots x_{n-1})})}\cdot2mp^{2m},
\]
where $J(\Gamma_{n}^{(x_{1}\ldots x_{n-1})})$ is the diameter
of the kernel of the projection to the lamplighter. Take a large enough
number $q_{n}$ such that 
\[
q_{n}\ge\max_{x_{1}\ldots x_{n-1}\in\{0,1\}^{n-1}}4^{J(\Gamma_{n}^{(x_{1}\ldots x_{n-1})})}.
\]
Next, we take $A_{2n-1}$ to be a sufficiently large such that 
\[
A_{2n-1}\ge2\max\left\{ \ell_{n}^{(0)},1/h_{n}^{(0)},2q_{n}\right\} ,
\]
and let $A_{2n}=nA_{2n-1}$, $\ell_{n}^{(1)}\ge 16A_{2n}$. After choosing
$\ell_{n}^{(1)}$, we have also defined $G_{n}^{(w)}$ for $w\in\{0,1\}^{n}$
that ends with $1$. 

By construction, for each infinite string $w\in\{0,1\}^{\mathbb{N}}$,
we have a sequence of groups 
\[
G_{1}^{(w_{1})}\to G_{2}^{(w_{2})}\to\ldots\rightarrow G_{n}^{(w_{n})}\rightarrow\ldots.,
\]
 where $w_{n}$ is the prefix of length $n$ of $w$. Denote by $G^{(w)}$
the direct limit of this sequence. By Claim \ref{claim:k_nBn} and \ref{claim:lnGn}, we have that the injectivity
radius $G^{(x_{1}\ldots x_{i})}\to G^{(\omega)}$ is at least $k_{i+1}$. 

Now we verify the claim on F{\o}lner function of $G^{(w)}$, write
$w=x_{1}x_{2}\ldots$. 

Case 1: $x_{i}=0$. Then as in the construction, the isoperimetric constant
$h\left(G^{(x_{1}\ldots x_{i})}\right)\ge\frac{2}{A_{2i-1}}$. It
follows that there is no set $V\subset G^{(w)}$ within the injectivity
radius of $G^{(x_{1}\ldots x_{i})}\to G^{(\omega)}$ with isoperimetry
$\#\partial_{S}V/\#V<\frac{1}{A_{2i-1}}$. Therefore for $m\in[A_{2i-1},A_{2i}]$,
\[
\fol_{G^{(w)}}(m)\ge k_{i+1}/2\ge F(m).
\]

Case 2: $x_{i}=1$. Then by Claim \ref{claim:lnGn}, the balls of radius $\ell_{i}^{(1)}/2$
around identity coincide in $G^{(\omega)}$ and $\Gamma_{i}^{(x_{1}\ldots x_{i-1})}$.
Note that in $\Gamma_{i}^{(x_{1}\ldots x_{i-1})}$, for $m\le \ell_{i}^{(1)}/16$,
the lift of the standard F{\o}lner set with isoperimetry $1/m$ of the
lamplighter group are contained in ball of radius $\ell_{i}^{(1)}/2$
around the identity. It follows that in this case, for $m\in[A_{2i-1},A_{2i}]$,
\[
\fol_{G^{(w)}}(m)\le 4^{J(\Gamma_{i}^{(x_{1}\ldots x_{i-1})})}\cdot2mp^{2m}\le(2p)^{2m}.
\]
\end{proof}

\begin{cor}

In the setting of Proposition \ref{fastslow}, take the function $F$ to be an increasing super-exponential function: 
$\log F(n)/n\to \infty$. 
If $w,w'$ are two infinite sequences that are not eventually the
same, then $G^{(w)}$ and $G^{(w')}$ are not quasi-isometric.

\end{cor}
\begin{proof}
Since F{\o}lner functions of quasi-isometric groups are equivalent, if, on the contrary,
$G^{(w)}$ and $G^{(w')}$ are quasi-isometric, then there exists a constant $C>0$ such that
$\fol_{G^{(w')}}(m/C)/C\le\fol_{G^{(w)}}(m)\le C\fol_{G^{(w')}}(Cm)$.
If $w$ and $w'$ are not eventually the same, then there exists $i$
such that $w_{i}\neq w_{i}'$, say $w_{i}=1$, $w_{i}'=0$, such that
the corresponding interval satisfies that $A_{2i}/A_{2i-1}>2C$ and
$F(n/C)/(2p)^{2n}>2C$ for $n\in\left[A_{2i-1},A_{2i}\right]$. Then
by Proposition \ref{fastslow}, we have for $n: n/C,  n
\in\left[A_{2i-1},A_{2i}\right]$,
\[
\fol_{G^{(w')}}(n/C)/C\ge F(n/C)/C>2\fol_{G^{(w)}}(n),
\]
a contradiction. 
\end{proof}


%





\section{Subgroups}

In the previous section, we have constructed a family of lacunary diffusive groups (of cardinality continuum).
We explain now that any infinite solvable subgroup of these groups is virtually cyclic.

It is well known that some hyperbolic groups admit finitely generated subgroups that are not hyperbolic. The first example of this kind is due to Rips, who constructed
in \cite{rips} a rich family of possible normal finitely generated subgroups
in word hyperbolic groups. Many groups in his construction admit subgroups which are not finitely presented, and they  provide first examples of finitely generated subgroups in hyperbolic groups that are not hyperbolic.

A first finitely presented example of this kind (a finitely presented non-hyperbolic subgroup in a hyperbolic group) is due to Brady \cite{brady}.
For more constructions of hyperbolic groups with non-hyperbolic finitely
presented subgroups see \cites{lodha, kropholler, italiano, llosapy}.

\begin{rem}
Note that there exist hyperbolic groups that admit a finitely generated
subgroup which is not lacunary hyperbolic.
Indeed, any hyperbolic group $G$ that admits a finitely presented subgroup $H$ which is not hyperbolic provides such an example:
any lacunary hyperbolic finitely presented
group $H$ is hyperbolic (see  \cite{gromovhyperbolic} and for a detailed proof, see  Appendix by Kapovich, Kleiner in \cite{olshosinsapir}).
\end{rem}

While subgroups of hyperbolic groups do not need to be hyperbolic, it is well known that subgroups of free groups are free (and hence finitely generated subgroups of virtually free group are virtually free).
We will show that under some appropriate assumption on a direct limit of virtually free
group, all finitely generated subgroups of this group are lacunary hyperbolic:





We consider a sequence of groups $G_{i}$ with generating sets of
fixed cardinality and epimorphisms $G_{i}\to G_{i+1}$. Denote by
$R_{i}$ the injectivity radius of $G_{i}\to G_{i+1}$. 
In what follows, we assume that $G_{i}$ is a virtually free group,
and the injectivity radius $R_i$ of the projection $G_{i}\to G_{i+1}$ increases to $\infty$ as $i\to\infty$.
Given a constant $C$, write
$$\Delta(G,S,C)=\sup\{\delta(\langle T\rangle,T):T\subseteq B_G(e,C)\},$$
that is the largest hyperbolicity constant for subgroups with generating set 
contained in ball of radius $C$. Note that this number is finite when $G$ is virtually free.
\begin{lem}
\label{lem:Hlacunary} For $G$ being a direct limit of a sequence
of virtually free groups $G_{n}$ with injectivity radius $R_n$ of 
the projection $G_n\to G_{n+1}$ satisfying that for any constant $C>0$,
$R_n\gg\Delta(G_n,S,C)$.
Then any finitely generated infinite subgroup $H$ of $G$ is lacunary
hyperbolic.
\end{lem}

\begin{proof}
Denote by $S$ a finite generating set of $G$ and $T$ a finite generating
set of $H$. Let $C=\max_{t\in T}|t|_{S}$. 
For $n$ such that $R_n\ge C$. Denote by $H_{n}$ the subgroup of $G_n$ generated by $T$. 
Note that the injectivity radius $R_{n}'$ of the projection $H_{n}\to H_{n+1}$
is at least $R_{n}/C$. Therefore we have $\delta(H_{n},T)/R_{n}'\to0$
as $n\to\infty$, by \cite[Theorem 1.1]{olshosinsapir}, $H$ is lacunary
hyperbolic. 
\end{proof}

For the OOS groups, and the generalization defined in the previous
section, for sufficiently fast growing $k_{n}$, $c_{n}$, $l_{n}$,
the assumptions in the setting above are satisfied. 

Now we are ready to prove Theorem \ref{thm:subgroupsid}. 
\begin{proof}[Proof of Theorem \ref{thm:subgroupsid}]

Take the generalized OOS group $G=G(\mathbf{k},\mathbf{c},\mathbf{l})$
as constructed in the previous section, such that the sequences $k_{n}$,
$c_{n}$, $l_{n}$ are rapidly increasing sequences satisfying the
conditions in Proposition \ref{lacdiffusive} and
Lemma \ref{lem:Hlacunary}. 

Let $H$ be a finitely generated infinite subgroup of $G$. Then,
by Lemma \ref{lem:Hlacunary}, we know that $H$ is lacunary hyperbolic.
It follows that some asymptotic cone of $H$ has cutpoints.


Now we consider a general identity. A result of Dru{ţ}u and Sapir
\cite{drutusapir2005}, Corollary 6.13
states that not virtually cyclic groups satisfying a universal law
(for example, solvable or more generally virtually solvable groups)
do not admit an asymptotic cone which has cut points (the latter property is called wide in that paper). Thus, lacunary
hyperbolic groups that are not virtually cyclic cannot satisfy an
identity, and cannot be quasi-isometric to a group satisfying an identity. 

The family of groups described in Proposition \ref{fastslow}
can be taken to satisfy the conditions of Proposition \ref{lacdiffusive} and Lemma \ref{lem:Hlacunary},
thus the statement holds for this family. We conclude that there is
a continuum of non-quasi-isometrically equivalent elementary amenable
groups with the stated property.
\end{proof}

If the identity in question is solvability (of some step), alternatively we can argue that any non-cyclic subgroup of our group $G$
has a very rapidly growing  F{\o}lner functions on some scales,  the indices  $(k_n,c_n, l_n)$ of the construction are such that  $k_n$ grows quickly enough compared to $k_j$, $c_j$, $l_j$ for $j<n$.
 But it is well-known (and follows from Magnus embedding) that a F{\o}lner function of a solvable group of solvability length $d$ is at most
$d-1$ iterated exponent of a polynomial. This provides an alternative argument to show that, in this case,
the non-cyclic subgroups of our groups are not quasi-isometric to a solvable group. 
Moreover, it shows that non-cyclic 
subgroups of our groups do not uniformly embed into a solvable group. Indeed, by the result 
\cite[Theorem 1.5]{tesseraetal}, one knows that in the case of uniform embedding of amenable groups, the F{\o}lner function of the group is asymptotically larger or equal 
that of the embedded group. 

\begin{rem} The paper \cite{erschlerzheng} includes various constructions of lacunary small
groups. In particular, it discusses some $3$-step solvable groups, which are not only lacunary but
small on all scales, with the F{\o}lner function bounded by $\exp(n)$ for all $n$. Some other $3$-step 
solvable groups are lacunary small (on some scales) but not small on some other scales.
Another construction from \cite{erschlerzheng}  is discussed and studied in the previous section and is used
for the proof of Theorem \ref{thm:subgroupsid}. 
\end{rem}




\end{document}